\documentclass[11pt,leqno]{amsart}
\newif\ifellipticcomparison
\ellipticcomparisontrue

\usepackage{iftex}
\ifPDFTeX
  \usepackage[T1]{fontenc}
  \usepackage{lmodern}
\fi
\usepackage{amsmath,amssymb,amsthm,mathrsfs}
\usepackage[textwidth=15cm,textheight=21.7cm,centering]{geometry}
\usepackage[colorlinks=true,linkcolor=blue,citecolor=blue,urlcolor=blue]{hyperref}
\numberwithin{equation}{section}
\allowdisplaybreaks[3]
\theoremstyle{plain}
\newtheorem{theorem}{Theorem}[section]
\newtheorem{proposition}[theorem]{Proposition}
\newtheorem{lemma}[theorem]{Lemma}
\newtheorem{corollary}[theorem]{Corollary}
\theoremstyle{definition}
\newtheorem{definition}[theorem]{Definition}
\theoremstyle{remark}
\newtheorem{remark}[theorem]{Remark}

\newcommand{\bq}{\mathbb{Q}}
\newcommand{\bz}{\mathbb{Z}}
\newcommand{\bfF}{\mathbb{F}}
\newcommand{\calO}{\mathcal{O}}
\newcommand{\ca}{\mathcal{A}}
\newcommand{\calL}{\mathcal{L}}
\newcommand{\scrB}{\mathscr{B}}
\newcommand{\slie}{\mathfrak{sl}_2}
\newcommand{\Zhat}{\widehat{\bz}}
\newcommand{\Id}{I_2}
\DeclareMathOperator{\GL}{GL}
\DeclareMathOperator{\SL}{SL}
\DeclareMathOperator{\PSL}{PSL}
\DeclareMathOperator{\PGL}{PGL}
\DeclareMathOperator{\Gal}{Gal}
\DeclareMathOperator{\End}{End}
\DeclareMathOperator{\Aut}{Aut}
\DeclareMathOperator{\tr}{tr}
\DeclareMathOperator{\Span}{Span}
\DeclareMathOperator{\pr}{pr}
\DeclareMathOperator{\ad}{ad}
\DeclareMathOperator{\Ad}{Ad}
\DeclareMathOperator{\diag}{diag}
\newcommand{\liebr}[2]{[#1,#2]_{\mathrm{Lie}}}
\newcommand{\grpbr}[2]{[#1,#2]_{\mathrm{grp}}}

\title[Explicit adelic index bounds for varieties of $\mathrm{GL}_2$-type]
{Explicit adelic index and local congruence bounds for abelian varieties of $\mathrm{GL}_2$-type}
\author{Junyun Chen}
\address{School of Mathematics and Statistics\\Hainan University\\Haikou 570228, China}
\email{jychen@hainanu.edu.cn}

\begin{document}

\begin{abstract}
Let $A$ be an abelian variety over a number field $K$ with $\End_K(A)=\End_{\overline K}(A)=\calO_E$, where $E$ is a totally real field of degree $\dim A$. We obtain an explicit upper bound for the index of the adelic Galois image in the group of integral $\calO_E$-linear automorphisms with scalar determinant. For each prime $\ell$, including $\ell=2$ and the primes ramified in $E$, we determine an explicit level at which the principal congruence subgroup of $\SL_2(\calO_E\otimes_{\bz}\bz_\ell)$ lies in the closed derived group of the $\ell$-adic image. The proof combines isogeny estimates with a study of commutators in the local Galois images.
\ifellipticcomparison
For elliptic curves without complex multiplication we improve Lombardo's local bounds at every prime.
\fi
\end{abstract}

\maketitle

\section{Introduction}\label{sec:intro}

Let $K$ be a number field with algebraic closure $\overline K$,
and let $G_K=\Gal(\overline K/K)$ denote its absolute Galois group.
Let $A$ be an abelian variety over $K$. For each rational prime
$\ell$, denote by $T_\ell(A)$ its $\ell$-adic Tate module and by
$\rho_{A,\ell}$ the corresponding continuous representation
\[
 \rho_{A,\ell}:G_K\longrightarrow\Aut_{\bz_\ell}(T_\ell(A)).
\]
We study the index of the image of $\prod_\ell\rho_{A,\ell}$.
Our main local problem is to find an explicit principal congruence
subgroup inside the derived group of $\rho_{A,\ell}(G_K)$.

For an elliptic curve without complex multiplication, Serre
\cite{Serre1968,Serre1972} proved that the image of the adelic
representation is open in $\GL_2(\Zhat)$. Lombardo
\cite{Lombardo2015} bounded its index explicitly in
terms of $[K:\bq]$ and the stable Faltings height of the curve. He
also treated products of pairwise geometrically nonisogenous elliptic
curves without complex multiplication \cite{LombardoProducts}.

We consider abelian varieties of $\GL_2$-type with real
multiplication. For the openness of the adelic image and the
independence of the local representations, see Ribet \cite{Ribet},
Chen--Cheng--Cui \cite{ChenChengCui} and the work
of Serre cited there. Lombardo
\cite[Theorem~1.4]{Lombardo2016} determined an explicit threshold
above which the local image at an unramified prime is as large as
the endomorphisms and the determinant allow. To bound the adelic
index we must also control the images at the remaining primes and
the relations among them.

\subsection{The adelic representation}\label{subsec:representation}

\begin{definition}[cf.\ {\cite{Ribet}}]
An abelian variety $A/K$ is \emph{of $\GL_2$-type with real
multiplication by $E$} if $\End_{\overline K}(A)\otimes_{\bz}\bq=E$
is a totally real field of degree $\dim A$.
\end{definition}

Throughout the paper, let $A/K$ be of $\GL_2$-type with real
multiplication by $E$, let $g=\dim A$, and assume that
\begin{equation}\label{eq:end}
 \End_K(A)=\End_{\overline K}(A)=\calO_E,
\end{equation}
where $\calO_E$ is the ring of integers of $E$.

For each rational prime $\ell$, let
\[
 R_\ell=\calO_E\otimes_{\bz}\bz_\ell
       =\prod_{\lambda\mid\ell}\calO_{E_\lambda},\qquad
 \ca_\ell=\{x\in\GL_2(R_\ell):\det x\in\bz_\ell^\times\}.
\]
Here $\bz_\ell^\times$ is embedded diagonally in $R_\ell^\times$.
Let $\chi_\ell:G_K\to\bz_\ell^\times$ denote the $\ell$-adic
cyclotomic character. By Lemma~\ref{lem:tate}, $T_\ell(A)$ is free
of rank two over $R_\ell$ and $\det_{R_\ell}\rho_{A,\ell}=\chi_\ell$.
After choosing an $R_\ell$-basis of $T_\ell(A)$, we therefore have
$\Gamma_\ell:=\rho_{A,\ell}(G_K)\subseteq\ca_\ell$.

Let $\Lambda$ denote the set of rational primes. For $S\subseteq\Lambda$ define
\[
 \ca_S=\prod_{\ell\in S}\ca_\ell,\qquad
 \rho_{A,S}=\prod_{\ell\in S}\rho_{A,\ell}:G_K\longrightarrow\ca_S,
 \qquad \Gamma_S=\rho_{A,S}(G_K).
\]
Our aim is to bound the index
\[
 I(A/K)=[\ca_\Lambda:\Gamma_\Lambda].
\]
For $g=1$ we have $\ca_\Lambda=\GL_2(\Zhat)$.

\subsection{The local and adelic bounds}\label{subsec:main}
Let $d=[K:\bq]$ and let $h=h_F(A)$ be the stable Faltings height,
with the normalization of \cite[\S 2]{Lombardo2015}. For a number
field $F$, let $D_F=|\operatorname{disc}(F)|$. Following
\cite[Theorem~2.1]{Lombardo2015}, we denote the isogeny bound of
Gaudron--R\'emond \cite[Th\'eor\`eme~1.4]{GaudronRemond} by
\begin{equation}\label{eq:b}
 b(D,r,\eta)=\left((14r)^{64r^2}D\max\{\eta,\log D,1\}^2\right)^{2^{10}r^3}.
\end{equation}
All logarithms without a subscript are natural logarithms.
For a profinite group $H$, let $H'$ denote its closed derived group.
For a commutative finite free $\bz_\ell$-algebra $R$ and $n\ge1$,
define the principal congruence subgroup
\[
 B_\ell(n;R)=\ker\bigl(\SL_2(R)\longrightarrow\SL_2(R/\ell^nR)\bigr).
\]
We abbreviate $B_\ell(n;\bz_\ell)$ to $B_\ell(n)$.

\begin{theorem}\label{thm:local}
Let $A/K$ be of $\GL_2$-type with real multiplication by $E$ and
satisfy \eqref{eq:end}. For every odd prime $\ell$ set
\begin{equation}\label{eq:todd}
 t_\ell=\max\{1,\lceil\log_\ell b(d\ell^{4g},2g,2h)\rceil\}.
\end{equation}
At $2$ set
\begin{equation}\label{eq:ttwo}
 t_2=\lceil\log_2 b(d\,2^{6g+2},2g,2h)\rceil+\lceil\log_2(3g)\rceil.
\end{equation}
Then for every rational prime $\ell$ we have
\begin{equation}\label{eq:local}
 \Gamma_\ell'\supseteq B_\ell(t_\ell;R_\ell)
       =\prod_{\lambda\mid\ell}B_\lambda(e_\lambda t_\ell),
\end{equation}
where $e_\lambda$ is the ramification index of $\lambda$ over $\ell$
and $B_\lambda(j)$ is the kernel of reduction modulo $\lambda^j$
in $\SL_2(\calO_{E_\lambda})$.
\end{theorem}

Neither the splitting of $\ell$ in $E$ nor the reduction of $A$ at
the places above $\ell$ enters the hypotheses. For example, if $E$
is real quadratic and $\ell\calO_E=\lambda^2$, the group on the
right of \eqref{eq:local} is $B_\lambda(2t_\ell)$, also for $\ell=2$.

For each $\lambda\mid\ell$, let $f_\lambda$ be its residue degree.
For $n\ge1$ let
\begin{equation}\label{eq:Q}
 Q_\ell(n)=\ell^{3gn}\prod_{\lambda\mid\ell}(1-\ell^{-2f_\lambda})
          =|\SL_2(R_\ell/\ell^nR_\ell)|.
\end{equation}
For the order formula see \eqref{eq:count}. For a finite
set $J$ of rational primes and $\ell\in J$, define
\[
 \kappa_\ell(J)=\max\bigl(\{0\}\cup
 \{v_\ell(p^{2f_\lambda}-1):p\in J,\ p\ne\ell,\ \lambda\mid p\}\bigr).
\]
For $S\subseteq\Lambda$, let $\mu_S$ denote the group of roots of
unity whose orders have all their prime divisors in $S$. Define
\[
 G(S)=\prod_{\ell\in S}\SL_2(R_\ell),\qquad
 U_S=\rho_{A,S}(G_{K(\mu_S)})=\Gamma_S\cap G(S).
\]
The last equality follows from the determinant formula in
Lemma~\ref{lem:tate}. For $J\subseteq S$ let $\pr_J$ denote
projection onto the factors indexed by $J$.

Let
\[
 X=\max\{7,\lceil b(d,g,h)^g\rceil,
                 \lceil b(2d,2g,2h)^{1/2}\rceil\},
 \qquad X_0=\max\{X,D_K,D_E\}.
\]

\begin{theorem}\label{thm:adelic}
Let $A/K$ be as in Theorem~\ref{thm:local} and $S\subseteq\Lambda$.
Let $J\subseteq S$ be a finite set containing every $\ell\in S$
such that $\ell\le X$ or $\ell\mid D_KD_E$. Then
\begin{equation}\label{eq:fullcong}
 \begin{aligned}
 U_S&=\pr_J U_S\times G(S\setminus J)\\
    &\supseteq\prod_{\ell\in J}B_\ell(t_\ell+\kappa_\ell(J);R_\ell)
                         \times G(S\setminus J).
 \end{aligned}
\end{equation}
The index satisfies
\begin{equation}\label{eq:mainindex}
 [\ca_S:\Gamma_S]\le [K\cap\bq(\mu_S):\bq]
        \prod_{\ell\in J}Q_\ell(t_\ell)
       \le d\prod_{\ell\in J}\ell^{3gt_\ell}.
\end{equation}
In particular,
\[
 [\ca_{\Lambda}:\Gamma_{\Lambda}]
     \le d\prod_{\ell\le X_0}Q_\ell(t_\ell)
     \le d\prod_{\ell\le X_0}\ell^{3gt_\ell}.
\]
Moreover, $\Gamma_S=\ca_S$ for $S=\{\ell\in\Lambda:\ell>X_0\}$.
\end{theorem}

For each $\ell>X_0$, Lombardo's theorem
\cite[Theorem~1.4]{Lombardo2016} implies $\Gamma_\ell=\ca_\ell$.
The last assertion of Theorem~\ref{thm:adelic} establishes
surjectivity onto the full product over these primes.
The term $\kappa_\ell(J)$ in \eqref{eq:fullcong} measures the
possible loss in the congruence level when we combine the local
inclusions. It does not enter \eqref{eq:mainindex}, since we can
estimate the index directly (Proposition~\ref{prop:finite}).

\ifellipticcomparison
\subsection{Comparison with Lombardo's bounds for elliptic curves}\label{subsec:comparison}
We first consider the group-theoretic bound at $2$.
For a closed subgroup $H\subseteq\GL_2(\bz_2)$ trivial modulo $4$, let
\[
 \calL(H)=\Span_{\bz_2}\left\{x-\frac{\tr x}{2}\Id:x\in H\right\}.
\]
Suppose that $\det H\subseteq1+8\bz_2$ and that
$\calL(H)\supseteq2^s\slie(\bz_2)$ for a positive integer $s$. By
\cite[Theorem~5.1(1)]{Lombardo2015}, $H'$ contains $B_2(12s+2)$.
Under the same hypotheses, Corollary~\ref{cor:twoell} shows that
$s\ge2$ and
\begin{equation}\label{eq:improvedlocal}
 H'\supseteq B_2(2s+5).
\end{equation}
The coefficient of $s$ is optimal (Remark~\ref{rem:optimal-slope}).

For a non-CM elliptic curve $A/K$ and a prime $\ell$, we use
the auxiliary field $K_\ell$ of \cite[\S 7]{Lombardo2015}.
Suppose first that $\ell$ is odd. If $\Gamma_\ell'=\SL_2(\bz_\ell)$,
take $K_\ell=K$. Otherwise, by \cite[Theorem~4.2(ii)]{Lombardo2015},
we may choose a closed subgroup of $\Gamma_\ell$ of index at most
$24$ satisfying the hypotheses of part~(i) of that theorem.
Let $K_\ell$ be the fixed field of its inverse image under
$\rho_{A,\ell}$. At $2$ take
$K_2=K(A[4],\mu_8)$, of degree at most $192$ over $K$.
In each case let $H_\ell=\rho_{A,\ell}(G_{K_\ell})$.

For an abelian variety $B/F$, let $b_0(F,B)$ be the least positive
integer such that every abelian variety $F$-isogenous to $B$ admits
an $F$-isogeny to $B$ of degree dividing $b_0(F,B)$
\cite[\S 2]{Lombardo2015}. As in \cite[\S 7]{Lombardo2015}, let
\[
 v=v_\ell(2),\qquad D(\ell)=b_0(K_\ell,A)^5 b_0(K_\ell,A^2),
\]
where we suppress base change to $K_\ell$. Lombardo's local bound
depends on the $\ell$-part of $D(\ell)$. The additive index in the
next theorem divides the second factor alone. We use the convention
$B_\ell(0)=\SL_2(\bz_\ell)$.

\begin{theorem}\label{thm:elllocal}
Let $A/K$ be an elliptic curve with $\End_{\overline K}(A)=\bz$.
Fix a prime $\ell$ and choose $K_\ell$ and $H_\ell$ as above.
Define $a_\ell$ by
\[
 \ell^{a_\ell}=[M_2(\bz_\ell):\Span_{\bz_\ell}H_\ell].
\]
Then $\ell^{a_\ell}\mid b_0(K_\ell,A^2)$, with $a_2\ge7$ if
$\ell=2$, and
\begin{equation}\label{eq:elllocal}
 \Gamma_\ell'\supseteq H_\ell'\supseteq
 \begin{cases}
   B_\ell(4a_\ell) & \text{if $\ell$ is odd},\\
   B_2(a_2+2) & \text{if $\ell=2$}.
 \end{cases}
\end{equation}
Suppose that $n>v$ is an integer and
$\ell^{n-v}\nmid b_0(K_\ell,A^2)$. For odd $\ell$ we then have
$H_\ell'\supseteq B_\ell(4n-4)$. For $\ell=2$ we have $n\ge9$
and $H_2'\supseteq B_2(n)$.
\end{theorem}

For the same $H_\ell$ and integer $n>v$, we compare the levels $r$
at which $B_\ell(r)\subseteq H_\ell'$. The smaller the level, the
larger the subgroup.
\[
 \renewcommand{\arraystretch}{1.25}
 \setlength{\arraycolsep}{8pt}
 \begin{array}{lccc}
 \hline
 &\text{Hypothesis}&\ell\text{ odd}&\ell=2\\[2pt]\hline
 \text{Lombardo \cite[Theorem~7.5]{Lombardo2015}}
   &\ell^{n-v}\nmid D(\ell)&16n-4&48n-10\\
 \text{Theorem~\ref{thm:elllocal}}
   &\ell^{n-v}\nmid b_0(K_\ell,A^2)&4n-4&n\\[2pt]\hline
 \end{array}
\]
The first hypothesis implies the second, so the new exponents apply
whenever Lombardo's hypothesis holds. In particular, for odd $\ell$
we obtain $H_\ell'=\SL_2(\bz_\ell)$ as soon as
$\ell\nmid b_0(K_\ell,A^2)$, by taking $n=1$.

The local index estimates in Corollary~\ref{cor:elllocalindex}
use only the divisibility property of $b_0$. For the adelic index
we apply the isogeny estimate \eqref{eq:b} to $A^2$. Let
$H_A=\max\{1,h_F(A),\log d\}$. The following table compares the
constants in the bound $I(A/K)<C(dH_A^2)^\alpha$ over arbitrary
number fields.
\[
 \renewcommand{\arraystretch}{1.3}
 \setlength{\arraycolsep}{10pt}
 \begin{array}{lcc}
 \hline
 &C&\alpha\\[2pt]\hline
 \text{Lombardo \cite[Corollary~9.3]{Lombardo2015}}
    &\exp(10^{21483})&2.4\cdot10^{10}\\
 \text{Corollary~\ref{cor:ellheight}}
    &\exp(10^{14400})&516097\\[2pt]\hline
 \end{array}
\]
We explain the size of $C$ in \S\ref{subsec:height}.
For $K=\bq$, Furio \cite{Furio} obtained a much stronger bound
in terms of the stable Faltings height.
\fi

\subsection{Outline of the proof}
If $e_1,e_2$ form a basis of $A[\ell^m]$ over $R_\ell/\ell^mR_\ell$, then an endomorphism
of $A^2$ killing the single point $(e_1,e_2)$ kills the whole of
$A^2[\ell^m]$. In \S\ref{sec:algebra} we apply an isogeny estimate
to the quotient of $A^2$ by the subgroup generated by the Galois
orbit of this point. This bounds the additive index of the
$\bz_\ell$-span of the image in $M_2(R_\ell)$.

At odd primes we project this lattice onto the traceless matrices
and apply Pink's theorem \cite{Pink1993}. At $2$ we use successive
squaring to pass from logarithmic differences to commutators.
We treat these two cases in \S\ref{sec:odd} and \S\ref{sec:two},
respectively. In \S\ref{sec:adelic} we combine the local estimates
to bound the adelic index.
\ifellipticcomparison
In \S\ref{sec:elliptic} we specialize the argument at $2$ to
$R=\bz_2$ to obtain \eqref{eq:improvedlocal}. We then prove
Theorem~\ref{thm:elllocal} and combine the local bounds for
elliptic curves.
\fi

\section{An isogeny estimate for the algebra generated by the image}
\label{sec:algebra}

The following result of Ribet applies at every prime $\ell$.
Indeed, by \eqref{eq:end} the index $[\calO_E:\End_K(A)]$ is one,
so the condition that $\ell$ be prime to this index is automatic,
even when $\ell$ ramifies in $E$.

\begin{lemma}[{\cite[Proposition~2.2.1 and Lemma~4.5.1]{Ribet}}]
\label{lem:tate}
Under \eqref{eq:end}, $T_\ell(A)$ is free of rank two over
$R_\ell$ and $\det_{R_\ell}\rho_{A,\ell}=\chi_\ell$.
\end{lemma}

For every finite extension $L/K$ in $\overline K$, define
\[
 \scrB_\ell(L)=\Span_{\bz_\ell}\rho_{A,\ell}(G_L)\subseteq M_2(R_\ell),
 \qquad i_\ell(L)=[M_2(R_\ell):\scrB_\ell(L)].
\]
Since $\rho_{A,\ell}(G_L)$ is a group, its $\bz_\ell$-span is a
unital subalgebra. It is closed, as is every $\bz_\ell$-submodule
of a finite free $\bz_\ell$-module. The choice of $\bz_\ell$ as
the ring of scalars will be essential in \S\ref{sec:two}.

The isogeny estimate we use is the explicit form of the theorem of
Masser--W\"ustholz \cite{MasserWustholz} due to Gaudron--R\'emond
\cite[Th\'eor\`eme~1.4]{GaudronRemond}. If $C/L$ is an abelian variety
and $C^*/L$ is $L$-isogenous to $C$, there is an $L$-isogeny
$C^*\to C$ of degree at most $b([L:\bq],\dim C,h_F(C))$.
We shall take $C=A_L^2$.

\begin{proposition}\label{prop:algebra}
For every finite extension $L/K$ and every finite set $P$ of rational
primes, the indices $i_\ell(L)$ are finite and
\begin{equation}\label{eq:algebra}
 \prod_{\ell\in P}i_\ell(L)\le b([L:\bq],2g,2h).
\end{equation}
More precisely, there is an abelian variety $C^*/L$, $L$-isogenous
to $A_L^2$, such that every $L$-isogeny $C^*\to A_L^2$ has degree
divisible by the product on the left of \eqref{eq:algebra}.
\end{proposition}
\begin{proof}
Fix $m\ge1$. For $\ell\in P$ let $R_{\ell,m}=R_\ell/\ell^mR_\ell$
and denote by $\scrB_{\ell,m}$ the image of $\scrB_\ell(L)$ in
$M_2(R_{\ell,m})$. Choose an $R_{\ell,m}$-basis $e_{1,\ell},e_{2,\ell}$
of $A[\ell^m]$, using the reduction of the chosen basis of $T_\ell(A)$.
The map
\[
 \iota_\ell:M_2(R_{\ell,m})\longrightarrow A^2[\ell^m],\qquad
       x\longmapsto(xe_{1,\ell},xe_{2,\ell})
\]
is an isomorphism of additive groups. In these coordinates the action
of $\sigma\in G_L$ is left multiplication by
$\rho_{A,\ell}(\sigma)\bmod\ell^m$. Thus
$C_{\ell,m}=\iota_\ell(\scrB_{\ell,m})$ is $G_L$-stable.

The sum $C_m=\bigoplus_{\ell\in P}C_{\ell,m}$ is direct, since its
summands have relatively prime orders. Consider the quotient isogeny
\[
 \pi_m:A_L^2\longrightarrow A_L^2/C_m,
 \qquad \deg\pi_m=\prod_{\ell\in P}|\scrB_{\ell,m}|.
\]
For any $L$-isogeny $\psi:A_L^2/C_m\to A_L^2$, the composite
$\alpha=\psi\pi_m$ lies in $M_2(\calO_E)$ by \eqref{eq:end}.
Let $\alpha_{ij}$ denote the $(i,j)$-entry of $\alpha$.
Since $\Id\in\scrB_{\ell,m}$, the point
$(e_{1,\ell},e_{2,\ell})$ belongs to $\ker\alpha$. Thus for $i=1,2$,
\[
 \alpha_{i1}e_{1,\ell}+\alpha_{i2}e_{2,\ell}=0.
\]
The basis property implies $\alpha_{ij}\equiv0\pmod{\ell^mR_\ell}$
for every $i,j$. Thus $\ker\alpha$ contains $A^2[\ell^m]$ for each
$\ell\in P$. Consequently
\[
 \prod_{\ell\in P}\ell^{4gm}\ \bigm|\ \deg\alpha
    =\deg\psi\prod_{\ell\in P}|\scrB_{\ell,m}|.
\]
As $|M_2(R_{\ell,m})|=\ell^{4gm}$, we have proved
\begin{equation}\label{eq:divides}
 \prod_{\ell\in P}[M_2(R_{\ell,m}):\scrB_{\ell,m}]\ \bigm|\ \deg\psi.
\end{equation}
There is a choice of $\psi$ with $\deg\psi\le b([L:\bq],2g,2h)$,
since $h_F(A^2)=2h_F(A)$. For each $\ell$ the modules
$\scrB_\ell(L)+\ell^mM_2(R_\ell)$ form a decreasing sequence of
bounded index and therefore stabilize. Their intersection is
$\scrB_\ell(L)$. Choose $m$ large enough for all $\ell\in P$.
Then \eqref{eq:divides} proves both \eqref{eq:algebra} and the
divisibility assertion with $C^*=A_L^2/C_m$.
\end{proof}

\begin{remark}\label{rem:monotone}
If $L\subseteq L'$, then $\scrB_\ell(L')\subseteq\scrB_\ell(L)$ and
$i_\ell(L)\mid i_\ell(L')$. Also, if $i_\ell(L)=\ell^a$, then
$\ell^aM_2(R_\ell)\subseteq\scrB_\ell(L)$. We shall also use the
value of the index to estimate brackets of lattices.
\end{remark}

\section{The local image at an odd prime}\label{sec:odd}

Let $\ell$ be an odd prime and $R$ a finite product of rings of
integers of finite extensions of $\bq_\ell$. Let $V=\slie(R)$ and
define the projection $\Theta:M_2(R)\to V$ by
\[
 \Theta(x)=x-\tfrac12\tr(x)\Id\qquad(x\in M_2(R)).
\]
For a closed pro-$\ell$ subgroup $S\subseteq\SL_2(R)$ let
\[
 \calL(S)=\Span_{\bz_\ell}\{\Theta(s):s\in S\},\qquad
 C(S)=\Span_{\bz_\ell}\{\tr(XY):X,Y\in\calL(S)\}.
\]
Brackets of lattices denote the $\bz_\ell$-span of the indicated
matrix brackets. In particular no extension of scalars to $R$ is
understood.

By Pink's theorem \cite[Theorem~3.3]{Pink1993},
\begin{equation}\label{eq:pink}
 S'=\{x\in\SL_2(R):\Theta(x)\in[\calL(S),\calL(S)],\quad
                         \tr x-2\in C(S)\}.
\end{equation}
Indeed, $R$ is compact and complete for the topology defined by its
Jacobson radical, and its quotient by that radical is killed by
$\ell$. These properties do not require the local fields to be
unramified.

\begin{lemma}\label{lem:smith}
Let $V$ be a finite free $\bz_\ell$-module endowed with an alternating
bilinear bracket, and let $L\subseteq V$ be a sublattice of index
$\ell^a$. Then $[L,L]\supseteq\ell^a[V,V]$.
\end{lemma}
\begin{proof}
Choose a basis $v_1,\ldots,v_r$ of $V$ such that
$L=\bigoplus_i\ell^{a_i}\bz_\ell v_i$, with $a_i\ge0$ and
$\sum_i a_i=a$. If $i\ne j$, then $a_i+a_j\le a$ and hence
\[
 \ell^a[v_i,v_j]=\ell^{a-a_i-a_j}[\ell^{a_i}v_i,\ell^{a_j}v_j]\in[L,L].
\]
The brackets with $i=j$ vanish.
\end{proof}

\begin{proposition}\label{prop:pink}
With the notation above, suppose that $[V:\calL(S)]\le\ell^t$ for an
integer $t\ge1$. Then $S'\supseteq B_\ell(t;R)$.
\end{proposition}
\begin{proof}
Let $e=E_{12}$, $f=E_{21}$ and $h_0=E_{11}-E_{22}$. For $z\in R$,
\[
 [ze,f]=zh_0,\qquad [h_0,ze]=2ze,\qquad [h_0,zf]=-2zf.
\]
Since $2$ is a unit, $[V,V]=V$. By Lemma~\ref{lem:smith},
$[\calL(S),\calL(S)]\supseteq\ell^tV$. Moreover,
$\ell^tV\subseteq\calL(S)$, and taking the traces of
$(\ell^te)(\ell^tzf)$ shows that $C(S)\supseteq\ell^{2t}R$.

For $x=\Id+\ell^tY\in B_\ell(t;R)$ we have
$\Theta(x)=\ell^t\Theta(Y)$ and
\[
 \tr x-2=\ell^t\tr Y=-\ell^{2t}\det Y,
\]
the last equality following from $\det x=1$. Both conditions in
\eqref{eq:pink} are satisfied.
\end{proof}

\begin{proof}[Proof of Theorem~\ref{thm:local} for odd $\ell$]
Take $L=K(A[\ell])$ and $H=\rho_{A,\ell}(G_L)$. Since
\[
 [L:K]\le |\GL_2(R_\ell/\ell R_\ell)|\le\ell^{4g},
\]
we deduce from Proposition~\ref{prop:algebra} that
$i_\ell(L)\le b(d\ell^{4g},2g,2h)\le\ell^{t_\ell}$. Every element
of $H$ is trivial modulo $\ell R_\ell$ and its determinant belongs to
$1+\ell\bz_\ell$. Since squaring is an automorphism of this group,
we obtain a continuous homomorphism
\[
 \nu:H\longrightarrow\SL_2(R_\ell),\qquad
        x\longmapsto(\det x)^{-1/2}x.
\]
Its image $S$ is compact and lies in $B_\ell(1;R_\ell)$. The latter
is a pro-$\ell$ group, since its successive congruence quotients embed
in additive matrix groups in characteristic $\ell$.

The scalars used in defining $\nu$ belong to $\bz_\ell^\times$.
Consequently $\Span_{\bz_\ell}S=\scrB_\ell(L)$ and $S'=H'$. The
surjective linear map $\Theta:M_2(R_\ell)\to\slie(R_\ell)$ takes
$\scrB_\ell(L)$ onto $\calL(S)$, whence
\[
 [\slie(R_\ell):\calL(S)]\le i_\ell(L)\le\ell^{t_\ell}.
\]
It follows from Proposition~\ref{prop:pink} that
$B_\ell(t_\ell;R_\ell)\subseteq S'=H'\subseteq\Gamma_\ell'$.
The formula in terms of $B_\lambda$ follows from
$\ell^n\calO_{E_\lambda}=\lambda^{ne_\lambda}\calO_{E_\lambda}$.
\end{proof}

\section{The local image at 2}\label{sec:two}

Let $R$ be a commutative unital $\bz_2$-algebra, free of rank
$g\ge1$ as a $\bz_2$-module. Let $M=M_2(R)$ and $V=\slie(R)$.
All spans are taken over $\bz_2$. For the Lie bracket and the
group commutator we use the notation
\[
 \liebr{X}{Y}=XY-YX,\qquad \grpbr{s}{t}=sts^{-1}t^{-1}.
\]
For $X\in M$ and $s\in\GL_2(R)$, let $\ad(X)$ and $\Ad(s)$
denote the maps $Y\mapsto\liebr{X}{Y}$ and $Y\mapsto sYs^{-1}$,
respectively.

\begin{proposition}\label{prop:twoindex}
Let $S$ be a closed subgroup of $B_2(2;R)$ and let
$\scrB=\Span_{\bz_2}S$. If $[M:\scrB]=2^a$, then
\begin{equation}\label{eq:twoindex}
 S'\supseteq B_2\bigl(a+\lceil\log_2(3g)\rceil;R\bigr).
\end{equation}
\end{proposition}

We require only that the additive index $[M:\scrB]$ be finite.
For $j\ge2$ the exponential and logarithm are inverse bijections
between $2^jM$ and $\Id+2^jM$, and between $2^jV$ and $B_2(j;R)$. Indeed,
the series converge in the filtration by powers of $2$, and
$\det(\exp Y)=\exp(\tr Y)$. The formal identities can be checked in
$R[1/2]$ and used in $R$ since $R$ is torsion-free. This argument
allows nilpotents in $R/2R$.

\subsection{The lattice of logarithmic differences}
The projection $\Theta$ used in \S\ref{sec:odd} does not preserve
$M_2(R)$ at $2$. For instance,
$\Theta(E_{11})=\tfrac12(E_{11}-E_{22})$. On the other hand,
$\log t\in4V$ for every $t\in S$. To study the commutator
$sts^{-1}t^{-1}$ we compare $\log(sts^{-1})$ with $\log t$.
Let $A_s=\Ad(s)$ and define
\begin{equation}\label{eq:FW}
 F=\Span_{\bz_2}\{\log t:t\in S\},\qquad
 W=\Span_{\bz_2}\{(A_s-1)\log t:s,t\in S\}.
\end{equation}
Both modules are stable under conjugation by $S$, and
$W\subseteq F\subseteq4V$. We first bound $W$ from below and then
estimate the action of $\ad(F)$ on $W$.

\begin{lemma}\label{lem:twoW}
Under the hypotheses of Proposition~\ref{prop:twoindex},
\begin{equation}\label{eq:Wbounds}
 W\supseteq 2^{8g-7}\liebr{\scrB}{\scrB}\supseteq 2^{a-1}V.
\end{equation}
\end{lemma}
\begin{proof}
For $s\in S$ set
\[
 u_s=\tfrac12\tr s,\qquad X_s=s-u_s\Id,\qquad x_s=(u_s^2-1)/4.
\]
If $s=\Id+4C$, then $1=\det s=1+4\tr C+16\det C$, so
$u_s=1-8\det C$. In particular $u_s\in1+8R$, $X_s\in4V$ and
$x_s\in4R$. By Cayley--Hamilton,
\[
 X_s^2=4x_s\Id,\qquad s^{-1}=u_s\Id-X_s.
\]
Let $T_s=\bz_2[x_s]$. The characteristic polynomial of multiplication
by $x_s$ on $R$ shows that $1,x_s,\ldots,x_s^{g-1}$ span $T_s$ over
$\bz_2$. In particular $T_s$ is closed. We have
\[
 u_s^{-1}=(1+4x_s)^{-1/2}
       =\sum_{i\ge0}(-1)^i\binom{2i}{i}x_s^i\in T_s.
\]
The square root is the one congruent to $1$ modulo $4R$, which is
unique by the logarithm. We factor out $u_s\Id$ in $s$ and $s^{-1}$
and subtract the two logarithmic series to obtain
\begin{equation}\label{eq:twocoeff}
 \log s=c_sX_s,\qquad
 c_s=u_s^{-1}\sum_{i\ge0}\frac{(4x_su_s^{-2})^i}{2i+1}\in T_s^\times.
\end{equation}
Indeed, $c_s\in T_s\cap(1+4R)$. Since $(1-c_s)^j\in4^jR$,
the series $\sum_{j\ge0}(1-c_s)^j$ converges to $c_s^{-1}$ in $R$.
Its partial sums lie in $T_s$, which is closed in $R$, so
$c_s^{-1}\in T_s$.

Since $W$ need not be an $R$-module, we must justify multiplication
by $u_s^{-1}$ and $c_s^{-1}$. Let $D_s=A_s+A_s^{-1}-2$. For any
$Y$ with $X_sY+YX_s=0$ we have
\[
 D_sY=4(u_s^2-1)Y=16x_sY.
\]
This identity holds for every $R$-multiple of $Y$. If $Y\in W$,
then $D_s^iY=16^ix_s^iY\in W$ for $0\le i<g$ by the stability of
$W$ under $A_s$ and $A_s^{-1}$. Since these powers of $x_s$ span
$T_s$ over $\bz_2$, we obtain
\begin{equation}\label{eq:Tscalar}
 Y\in W,\quad X_sY+YX_s=0
 \quad\Longrightarrow\quad 16^{g-1}T_sY\subseteq W.
\end{equation}

For $s,t\in S$ let $Z=\liebr{s}{t}=\liebr{X_s}{X_t}$.
As the squares of $X_s$ and $X_t$ are scalar, $Z$ anticommutes with
both of them. By \eqref{eq:twocoeff},
\[
 (A_s-A_s^{-1})\log t=2u_sc_tZ\in W.
\]
Applying \eqref{eq:Tscalar} first with $u_s^{-1}\in T_s$ and then
with $c_t^{-1}\in T_t$, we find $2\cdot16^{2g-2}Z\in W$. Taking
the span proves the first inclusion in \eqref{eq:Wbounds}.

For the second inclusion, observe that the image of $\scrB$ modulo
$4M$ is generated by $\Id$ and has order four. Indeed,
$\Id\in S$ and $S\subseteq\Id+4M$, so
\[
 \bz_2\Id\subseteq\scrB\subseteq\bz_2\Id+4M.
\]
Thus in a Smith basis $v_1,\ldots,v_{4g}$ of $M$ we have
\[
 \scrB=\bigoplus_{i=1}^{4g}2^{b_i}\bz_2v_i,\qquad
 b_1=0,\quad b_i\ge2\ (i>1),\qquad \sum_i b_i=a.
\]
For $i\ne j$, the bracket of the corresponding generators of
$\scrB$ contains the factor $2^{b_i+b_j}$. After
omitting the indices $i,j$, at least $4g-3$ of the remaining
exponents are at least two. Hence
\[
 b_i+b_j=a-\sum_{k\ne i,j}b_k\le a-2(4g-3)=a-8g+6.
\]
As in Lemma~\ref{lem:smith}, it follows that
\[
 \liebr{\scrB}{\scrB}\supseteq2^{a-8g+6}\liebr{M}{M}
                         =2^{a-8g+6}V.
\]
For the equality, bracket with $E_{11}$ to get the off-diagonal
matrices, and use $\liebr{zE_{12}}{E_{21}}=z(E_{11}-E_{22})$ for
$z\in R$. Multiplication by $2^{8g-7}$ proves the assertion.
\end{proof}

For the rest of this section let $r=\operatorname{rank}_{\bz_2}V=3g$
and $c=\lceil\log_2r\rceil$. Although $W$ is stable under $A_s$,
the denominators in the series for $\log A_s$ require an estimate.

\begin{lemma}\label{lem:stable}
With the notation of \eqref{eq:FW}, we have
\begin{equation}\label{eq:stable}
 \liebr{F}{W}\subseteq2^{1-c}W\qquad\text{in }V[1/2].
\end{equation}
\end{lemma}
\begin{proof}
Fix $s\in S$ and let $P=A_s-1$. Then $PW\subseteq W$ and
$PV\subseteq4V$. The coefficient of $T^{r-i}$ in the characteristic
polynomial of $P$ on the rank-$r$ module $V$ is divisible by $4^i$.
By Cayley--Hamilton and induction on $j$,
\begin{equation}\label{eq:Ppower}
 P^jW\subseteq4^{\max(0,j-r+1)}W\qquad(j\ge0).
\end{equation}
For $j<r$ this follows from $PW\subseteq W$. For $j\ge r$, the term of the
recurrence involving $P^{j-i}$ is in
$4^{i+\max(0,j-i-r+1)}W\subseteq4^{j-r+1}W$.

For $1\le j<r$ one has $v_2(j)\le c-1$, whereas for $j\ge r$ one
has $v_2(j)\le c+j-r$. It follows from \eqref{eq:Ppower} that each
term of $\log A_s=\sum_{j\ge1}(-1)^{j+1}P^j/j$ carries $W$ into
$2^{1-c}W$, and that the series converges there on $W$. Since
$A_s=\exp(\ad(\log s))$ and $\ad(\log s)$ maps $V$ into $4V$, we
have $\log A_s=\ad(\log s)$. Taking the $\bz_2$-span over $s\in S$
proves \eqref{eq:stable}.
\end{proof}

\subsection{From logarithmic differences to commutators}
\label{subsec:squaring}

In passing from logarithmic differences to group commutators we
must control the error inside $W$. The next lemma applies to any
$\bz_2$-submodule of $M$ satisfying the indicated bracket condition.

\begin{lemma}\label{lem:logcongruence}
Let $W_*\subseteq M$ be a $\bz_2$-submodule, and suppose that
$X_1,X_2\in4M$ satisfy
\[
 X_1+X_2\in W_*,\qquad \liebr{X_i}{W_*}\subseteq2W_*
 \quad(i=1,2).
\]
Then
\begin{equation}\label{eq:logcongruence}
 \log\bigl(\exp(2X_1)\exp(2X_2)\bigr)
       \equiv2(X_1+X_2)\pmod{4W_*}.
\end{equation}
\end{lemma}
\begin{proof}
We use successive squaring to control the denominators of the
logarithm. The key point is that the averaging operator in
\eqref{eq:logrecurrence} preserves $W_*[[T]]$.

Let $T$ be a central variable. In $M[1/2][[T]]$ define
\[
 u(T)=\exp(TX_1)\exp(TX_2),\qquad
 L(T)=\log u(T)=\sum_{j\ge1}L_jT^j.
\]
To show that $L'(T)\in W_*[[T]]$, consider the normalized
logarithmic derivatives
\[
 v_n(T)=u(T)^{2^n},\qquad
 D_n(T)=2^{-n}v_n'(T)v_n(T)^{-1}\qquad(n\ge0).
\]
Differentiating $v_{n+1}=v_n^2$ and multiplying on the right by
$2^{-n-1}v_n^{-2}$, we obtain
\begin{equation}\label{eq:logrecurrence}
 D_{n+1}(T)=\frac{1+\Ad(v_n(T))}{2}\,D_n(T).
\end{equation}

By the bracket hypothesis and $v_2(j!)\le j-1$,
\[
 \frac{\ad(X_i)^j}{j!}W_*
       \subseteq 2^{j-v_2(j!)}W_*\subseteq2W_*
       \qquad(i=1,2,\ j\ge1).
\]
Since $\Ad(\exp(TX_i))=\exp(T\ad(X_i))$, conjugation by $u(T)$,
and hence by $v_n(T)$, acts as the identity modulo $2W_*[[T]]$
on $W_*[[T]]$. Thus the division by $2$ in
\eqref{eq:logrecurrence} preserves integrality on this module.
Moreover,
\[
 D_0(T)=X_1+\exp(T\ad(X_1))X_2
       =\exp(T\ad(X_1))(X_1+X_2)\in W_*[[T]].
\]
It follows by induction that $D_n(T)\in W_*[[T]]$ for all $n$.

We next pass to the coefficientwise $2$-adic limit. Since
$v_n(T)=\exp(2^nL(T))$ and $L(0)=0$, we have
\[
 \frac{v_n(T)-\Id}{2^n}
   =L(T)+\sum_{k\ge2}\frac{2^{n(k-1)}}{k!}L(T)^k
   \longrightarrow L(T).
\]
Only finitely many terms contribute to each coefficient, and
$v_n(T)^{-1}\to\Id$ in the same sense. Differentiating coefficientwise
and multiplying on the right by $v_n(T)^{-1}$, we find
$D_n(T)\to L'(T)$. As $W_*$ is closed in $M[1/2]$, this proves
\begin{equation}\label{eq:logcoeff}
 jL_j\in W_*\qquad(j\ge1).
\end{equation}

It remains to evaluate at $T=2$. This substitution commutes with
the formal logarithm. Indeed, $X_i\in4M$ implies
$u(T)-\Id\in4T M[[T]]$, so the $k$-th term of the logarithmic
series belongs to $2^{2k-v_2(k)}T^k M[[T]]$. The series therefore
converges $2$-adically in $M[[T]]$, where evaluation at $2$ is
continuous.

For $j\ge3$, \eqref{eq:logcoeff} implies
$2^jL_j\in2^{j-v_2(j)}W_*\subseteq4W_*$. In degree two we need
the bracket hypothesis once more, since \eqref{eq:logcoeff} alone
only ensures $2L_2\in W_*$. Expanding to second order, we obtain
\[
 L_1=X_1+X_2,\qquad
 L_2=\tfrac12\liebr{X_1}{X_2}
     =\tfrac12\liebr{X_1}{X_1+X_2}\in W_*.
\]
Since $4W_*$ is closed in $M$, the sum of the terms $2^jL_j$
for $j\ge2$ lies in $4W_*$. Thus
$L(2)\equiv 2(X_1+X_2)\pmod{4W_*}$.
\end{proof}

\begin{lemma}\label{lem:twolift}
For $W$ as in \eqref{eq:FW} and $c=\lceil\log_2(3g)\rceil$ we have
\[
 \exp(2^{c+1}W)\subseteq S'.
\]
\end{lemma}
\begin{proof}
Fix $m\ge c+1$. We scale by $2^{m-1}$ so that the estimate in
Lemma~\ref{lem:stable} implies the bracket condition of
Lemma~\ref{lem:logcongruence}. For $Y\in F$ and $Z\in W$ set
\[
 X_1=2^{m-1}(Y+Z),\qquad X_2=-2^{m-1}Y,\qquad W_*=2^{m-1}W.
\]
Then $X_i\in4M$ and $X_1+X_2=2^{m-1}Z\in W_*$. Since
$W\subseteq F$, Lemma~\ref{lem:stable} implies
\[
 \liebr{X_i}{W_*}\subseteq2^{2m-2}\liebr{F}{W}
     \subseteq2^{m-c}W_*\subseteq2W_*\qquad(i=1,2).
\]
As $4W_*=2^{m+1}W$, Lemma~\ref{lem:logcongruence} now yields
\begin{equation}\label{eq:logdifference}
 \log\bigl(\exp(2^m(Y+Z))\exp(-2^mY)\bigr)
                   \equiv2^mZ\pmod{2^{m+1}W}.
\end{equation}

For $m\ge c+1$ let $C_m=\exp(2^mW)$. In \eqref{eq:logdifference}
take $Y=-V_1$ and $Z=U_1+V_1$ with $U_1,V_1\in W$. We obtain
\[
 \log\bigl(\exp(2^mU_1)\exp(2^mV_1)\bigr)
      \equiv2^m(U_1+V_1)\pmod{2^{m+1}W}.
\]
Thus $C_m$ is closed under multiplication, and it is closed under
inversion since $W$ is an additive group. The logarithm modulo
$2^{m+1}W$ is a surjective homomorphism with kernel $C_{m+1}$, so
\begin{equation}\label{eq:successivequotient}
 C_m/C_{m+1}\simeq2^mW/2^{m+1}W.
\end{equation}

For $s,t\in S$ take $Y=\log t$ and $Z=(A_s-1)Y$ in
\eqref{eq:logdifference}. Since $\exp(2^m A_sY)=st^{2^m}s^{-1}$,
we get
\[
 \log\grpbr{s}{t^{2^m}}\equiv2^m(A_s-1)\log t\pmod{2^{m+1}W}.
\]
The commutators on the left belong to $S'\cap C_m$. By the definition
of $W$ their images generate the quotient in \eqref{eq:successivequotient}.
Hence $C_m=(S'\cap C_m)C_{m+1}$ for every $m\ge c+1$. By iteration,
$C_m\subseteq S'C_j$ for every $j>m$. As $C_j\subseteq\Id+2^{j+2}M$
and $S'$ is closed, we obtain $C_m\subseteq S'$. Taking $m=c+1$
proves the lemma.
\end{proof}

\begin{proof}[Proof of Proposition~\ref{prop:twoindex}]
By Lemmas~\ref{lem:twoW} and~\ref{lem:twolift},
\[
 S'\supseteq\exp(2^{c+1}W)\supseteq\exp(2^{a+c}V)=B_2(a+c;R).
\]
\end{proof}

\subsection{The Galois image at 2}
We now apply Proposition~\ref{prop:twoindex} to the Galois image.
As at odd primes, we use Proposition~\ref{prop:algebra} to bound the
additive index. Here we need a bound for the degree of
$K_2=K(A[4],\mu_8)$ over $K$.

\begin{proof}[Proof of Theorem~\ref{thm:local} for $\ell=2$]
Let $H=\rho_{A,2}(G_{K_2})$ and $R=R_2$.
The action on $\mu_8$ has at most four values and prescribes the
determinant modulo $4$. Thus
\begin{equation}\label{eq:K2degree}
 [K_2:K]\le4|\SL_2(R/4R)|\le4|R/4R|^3=2^{6g+2}.
\end{equation}
For the middle inequality, the first column has at most $|R/4R|^2$
choices. For an admissible first column the determinant is a
surjective linear form on the second column, with $|R/4R|$ elements
in each fiber.

Every $x\in H$ is the identity modulo $4R$ and has determinant in
$1+8\bz_2$. The square map $1+4\bz_2\to1+8\bz_2$ is an
isomorphism, as follows by applying the $2$-adic logarithm. Thus
$x\mapsto(\det x)^{-1/2}x$ is a continuous homomorphism from $H$
to $B_2(2;R)$. Its image $S$ is closed. Since the multipliers
are scalar units, $S'=H'$ and $\Span_{\bz_2}S=\scrB_2(K_2)$.
By Proposition~\ref{prop:algebra},
\[
 2^a=[M_2(R):\Span_{\bz_2}S]=i_2(K_2)\le b(d\,2^{6g+2},2g,2h).
\]
Now apply Proposition~\ref{prop:twoindex} and use the factorization
of $2^{t_2}R$ into its local ideals. This completes the proof of
Theorem~\ref{thm:local}.
\end{proof}

\section{The index of the adelic image}\label{sec:adelic}

For each rational prime $p$ let $G_p=\SL_2(R_p)$, so that
$G(S)=\prod_{p\in S}G_p$. All homomorphisms of profinite groups
are understood to be continuous.

\subsection{Independence outside a finite set}
By Serre's independence criterion \cite[\S 7.1, Lemme~2]{Serre2013},
a closed subgroup of a product of profinite groups is the whole
product if it projects onto every factor and no two factors have
a common nontrivial finite simple quotient.

\begin{proposition}\label{prop:separate}
Let $S$ be a set of primes and $J\subseteq S$ a finite subset such
that every $p\in S\setminus J$ is at least $7$. Let $U$ be a closed
subgroup of $G(S)$ with $\pr_p U=G_p$ for $p\in S\setminus J$. Then
\[
 U=\pr_J U\times G(S\setminus J).
\]
\end{proposition}
\begin{proof}
We check the criterion for $\pr_J U$ and the groups $G_p$ with
$p\in S\setminus J$. For $p\ge7$ the group $G_p$ is perfect.
Indeed, elementary matrices generate $\SL_2$ over each local factor
of $R_p$, and conjugation by $\diag(2,2^{-1})$ multiplies their
parameters by $4$ or $1/4$. Since $4-1$ and $1/4-1$ are units,
each elementary matrix is a commutator. Reduction to the residue
fields has pro-$p$ kernel, so every nontrivial finite simple
quotient of $G_p$ is $\PSL_2(\bfF_{p^{f_\lambda}})$ for some
$\lambda\mid p$.

For $q\in J$, the only possible nonabelian composition factors
of finite quotients of closed subgroups of $G_q$ are $A_5$ and
$\PSL_2(\bfF_{q^a})$ with $q^a\ge4$. Indeed, the pro-$q$ kernel
of reduction and the residual centers contribute only cyclic
factors. The groups $\PSL_2(\bfF_2)$ and $\PSL_2(\bfF_3)$ are
solvable. For larger residue fields the assertion follows by
induction on the residue degree from Dickson's classification
\cite[Theorems~2.1 and~2.2]{Giudici}, since $\PSL_2$ has index at
most two in $\PGL_2$.
Projecting onto one coordinate at a time and taking kernels, we
obtain the same list, with $q$ ranging over $J$, for $\pr_J U$.

For $x=p^{f_\lambda}\ge7$ the order $x(x^2-1)/2$ exceeds $60$ and
distinguishes $\PSL_2(\bfF_x)$ from the groups in odd characteristic
different from $p$. If $y\ge4$ is a power of $2$ and
$x(x^2-1)/2=y(y^2-1)$, then $x>y$ and $x$ divides $y-1$ or $y+1$,
since $x$ is an odd prime power. Thus $x=y+1$, whence $y=4$,
a contradiction. Serre's criterion now applies.
\end{proof}

\subsection{The index and the congruence level}
For $n\ge1$, we have
\begin{equation}\label{eq:count}
 [G_p:B_p(n;R_p)]=|\SL_2(R_p/p^nR_p)|=Q_p(n).
\end{equation}
Reduction is surjective since elementary matrices lift. Over each
local factor $T=\calO_{E_\lambda}/\lambda^{ne_\lambda}$ there are
$|T|^2(1-p^{-2f_\lambda})$ unimodular first columns, each of which
extends to exactly $|T|$ matrices of determinant one. Multiplying
over $\lambda\mid p$ proves \eqref{eq:Q}.

\begin{remark}\label{rem:smaller}
In \eqref{eq:todd} one may replace $d\ell^{4g}$ by
$d(\ell-1)Q_\ell(1)$, since the residual determinant takes at most
$\ell-1$ values. Similarly, by \eqref{eq:K2degree} one may replace
$d\,2^{6g+2}$ in \eqref{eq:ttwo} by $4dQ_2(2)$. In particular,
$[K(A[4],\mu_8):K]\le192$ when $g=1$.
\end{remark}

\begin{proposition}\label{prop:finite}
Let $J$ be a finite set of primes and $U$ a closed subgroup of $G(J)$.
Suppose that $\pr_p U$ contains $P_p=B_p(n_p;R_p)$ for
every $p\in J$, where $n_p\ge1$ and $n_2\ge2$ if $2\in J$. Then
\begin{align}
 [G(J):U]&\le\prod_{p\in J}Q_p(n_p),\label{eq:directindex}\\
 U&\supseteq\prod_{p\in J}B_p(n_p+\kappa_p(J);R_p).
       \label{eq:simultaneous}
\end{align}
\end{proposition}
\begin{proof}
Let $P=\prod_{p\in J}P_p$, $N=U\cap P$ and $N_p=\pr_p N$.
Each $N_p$ is pro-$p$, so by \cite[\S 7.1, Lemme~2]{Serre2013}
we have $N=\prod_{p\in J}N_p$. Since $N$ is open and normal in $U$,
the surjection $U/N\twoheadrightarrow(\pr_p U)/N_p$ shows that
$[P_p:N_p]$ divides $[U:N]$. These indices are powers of distinct
primes. Their product $[P:N]$ therefore divides $[U:N]$, and
\[
 [G(J):U]=[G(J):P]\frac{[P:N]}{[U:N]}
       \le [G(J):P]=\prod_{p\in J}Q_p(n_p).
\]
This proves \eqref{eq:directindex} without imposing any
independence condition on the projections of $U$.

To prove \eqref{eq:simultaneous}, fix $p$ and let $U(p)$ be the
inverse image of $P_p$ in $U$. Then $P_p/N_p$ is a quotient of
$U(p)/N$. Projection away from $p$ induces an injection
\[
 U(p)/N\hookrightarrow\prod_{q\in J\setminus\{p\}}\SL_2(R_q/q^{n_q}R_q).
\]
For $q\ne p$ the kernel of reduction to the product of residue fields
is a $q$-group. It does not affect the $p$-part of the order of an
element. Each residual factor has order
$q^{f_\lambda}(q^{2f_\lambda}-1)$, and orders in a product are least
common multiples. Hence the exponent of the $p$-group $P_p/N_p$
divides $p^{\kappa_p(J)}$.

For the indicated values of $n_p$ the exponential and the logarithm
identify $p^{n_p}\slie(R_p)$ and $P_p$ as sets. Raising an element
to the power $p^k$ corresponds to multiplying its logarithm by $p^k$.
Consequently
\[
 B_p(n_p+\kappa_p(J);R_p)
    =\{x^{p^{\kappa_p(J)}}:x\in P_p\}\subseteq N_p.
\]
Taking the product and using the description of $N$ proves the result.
\end{proof}

\subsection{Proof of the adelic bounds}
Since $\det\rho_{A,p}=\chi_p$, the determinant on $\Gamma_S$ has
kernel $U_S$ and image of index $[K\cap\bq(\mu_S):\bq]$ in
$\prod_{p\in S}\bz_p^\times$. The determinant on $\ca_S$ is
surjective with kernel $G(S)$. Hence
\begin{equation}\label{eq:detindex}
 [\ca_S:\Gamma_S]=[K\cap\bq(\mu_S):\bq]\,[G(S):U_S].
\end{equation}
Moreover, $\Gamma_S'\subseteq U_S$ and $\pr_p\Gamma_S'=\Gamma_p'$
by compactness, so
\begin{equation}\label{eq:cycloproj}
 \pr_p U_S\supseteq\Gamma_p'\qquad(p\in S).
\end{equation}

\begin{proof}[Proof of Theorem~\ref{thm:adelic}]
For $p\in S\setminus J$ the prime $p$ is unramified in $K$ and $E$
and exceeds both thresholds of \cite[Theorem~1.4]{Lombardo2016}.
Thus $\Gamma_p=\ca_p$. The determinant sequence
\[
 1\longrightarrow G_p\longrightarrow\ca_p
   \xrightarrow{\det}\bz_p^\times\longrightarrow1
\]
is exact, since $u\mapsto\diag(u,1)$ is a section of the determinant.
The quotient is abelian, so $\ca_p'\subseteq G_p$. Conversely,
$G_p$ is perfect by the proof of Proposition~\ref{prop:separate},
whence $G_p=G_p'\subseteq\ca_p'$. Thus $\Gamma_p'=\ca_p'=G_p$.
By \eqref{eq:cycloproj} we have $\pr_p U_S=G_p$ for every
$p\in S\setminus J$. Proposition~\ref{prop:separate} now implies
$U_S=\pr_J U_S\times G(S\setminus J)$.

For $p\in J$ we have $\pr_p U_S\supseteq\Gamma_p'\supseteq
B_p(t_p;R_p)$ by Theorem~\ref{thm:local}. Apply
Proposition~\ref{prop:finite} to $\pr_J U_S$ with $n_p=t_p$.
We obtain \eqref{eq:fullcong} from \eqref{eq:simultaneous} and
\eqref{eq:mainindex} from \eqref{eq:directindex} and \eqref{eq:detindex}.

For the adelic index, take $S=\Lambda$ and
$J=\{\ell\in\Lambda:\ell\le X_0\}$ in \eqref{eq:mainindex}.
Omitting $2$ from both sets yields the corresponding bound for
the prime-to-$2$ image, with both products restricted to odd primes.

Finally, for $S=\{\ell\in\Lambda:\ell>X_0\}$ we may take
$J=\varnothing$, so $U_S=G(S)$. Primes outside $S$ are unramified
in $\bq(\mu_S)$, and those in $S$ are unramified in $K$. Thus
$K\cap\bq(\mu_S)$ is unramified at every finite prime and equals
$\bq$ by Minkowski's discriminant bound. Now \eqref{eq:detindex}
implies $\Gamma_S=\ca_S$.
\end{proof}

\ifellipticcomparison
\newpage
\section{The case of a non-CM elliptic curve}\label{sec:elliptic}

Throughout this section $A/K$ is an elliptic curve with
$\End_{\overline K}(A)=\bz$. Thus $R_\ell=\bz_\ell$ for all $\ell$.

\subsection{A congruence bound at 2}
For $R=\bz_2$ we can estimate the Lie brackets in
\eqref{eq:Wbounds} directly in terms of $\calL(H)$.

\begin{corollary}\label{cor:twoell}
Let $H\subseteq\GL_2(\bz_2)$ be closed, with $H\equiv\Id\pmod4$
and $\det H\subseteq1+8\bz_2$. If $\calL(H)\supseteq2^s\slie(\bz_2)$
for a positive integer $s$, then $s\ge2$ and
\[
 H'\supseteq B_2(2s+5).
\]
Moreover, $\Span_{\bz_2}H$ has finite index $2^a$ in $M_2(\bz_2)$,
with $a\ge7$, and $H'\supseteq B_2(a+2)$.
\end{corollary}
\begin{proof}
As in the proof of Theorem~\ref{thm:local} at $2$, let
$S=\{(\det x)^{-1/2}x:x\in H\}\subseteq B_2(2)$, using square
roots in $1+4\bz_2$. Since the multipliers are scalar units,
$S'=H'$, $\calL(S)=\calL(H)$ and
$\scrB:=\Span_{\bz_2}S=\Span_{\bz_2}H$.

Let $V=\slie(\bz_2)$. By the calculation in Lemma~\ref{lem:twoW},
$2^sV\subseteq\calL(S)\subseteq4V$, so $s\ge2$.
Since $\Id\in S$ and the half-traces lie in $\bz_2$, we have
$\scrB=\bz_2\Id\oplus\calL(S)$. The lattice $\bz_2\Id\oplus V$
consists of the matrices of even trace. Hence
\[
 2^a=[M_2(\bz_2):\scrB]=2[V:\calL(S)]\ge2^7.
\]
Proposition~\ref{prop:twoindex} with $g=1$ implies
$H'\supseteq B_2(a+2)$.

For the bound in terms of $s$, let $W$ be the lattice
\eqref{eq:FW} associated with $S$. The first inclusion in
\eqref{eq:Wbounds} and $\liebr{V}{V}\supseteq2V$ imply
\[
 W\supseteq2\liebr{\scrB}{\scrB}
   \supseteq 2\liebr{2^sV}{2^sV}\supseteq2^{2s+2}V.
\]
Since $\lceil\log_2 3\rceil=2$, Lemma~\ref{lem:twolift} yields
\[
 H'=S'\supseteq\exp(8W)\supseteq\exp(2^{2s+5}V)=B_2(2s+5).
 \qedhere
\]
\end{proof}

\begin{remark}\label{rem:optimal-slope}
The coefficient of $s$ in \eqref{eq:improvedlocal} cannot be
reduced. Take $H=B_2(s)$ with $s\ge2$. The matrices
$E_{12},E_{21},E_{11}-E_{22}+E_{12}-E_{21}$ form a basis of
$\slie(\bz_2)$ and have square zero. For each such $X$,
$\Id+2^sX\in H$, so $\calL(H)\supseteq2^s\slie(\bz_2)$.
Since $H$ is abelian modulo $2^{2s}$, we have $H'\subseteq B_2(2s)$.
Thus any uniform level $n(s)$ with $H'\supseteq B_2(n(s))$
must satisfy $n(s)\ge2s$.
\end{remark}

\subsection{The congruence subgroup at a fixed prime}
Let $K_\ell$ and $H_\ell$ be as in \S\ref{subsec:comparison}.
At odd primes we have $[K_\ell:K]=[\Gamma_\ell:H_\ell]\le24$
by construction. At $2$, the identity $\det\rho_{A,2}=\chi_2$
implies
\[
 H_2=\{x\in\Gamma_2:x\equiv\Id\pmod4,\ \det x\equiv1\pmod8\}.
\]

\begin{proof}[Proof of Theorem~\ref{thm:elllocal}]
For any finite extension $L/K$, apply Proposition~\ref{prop:algebra}
with $P=\{\ell\}$ and choose an $L$-isogeny $C^*\to A_L^2$ of
degree dividing $b_0(L,A^2)$. Then
\begin{equation}\label{eq:localdiv}
 i_\ell(L)\mid b_0(L,A^2).
\end{equation}
In particular, $i_\ell(K_\ell)=\ell^{a_\ell}$ divides $b_0(K_\ell,A^2)$.

By Remark~\ref{rem:monotone},
$\ell^{a_\ell}M_2(\bz_\ell)\subseteq\scrB_\ell(K_\ell)$.
The projection $\Theta(X)=X-\tfrac12\tr(X)\Id$ on $M_2(\bq_\ell)$
fixes traceless matrices, so
\[
 \calL(H_\ell):=\Theta(\scrB_\ell(K_\ell))
       \supseteq\ell^{a_\ell}\slie(\bz_\ell).
\]
At $2$ the reduction of $H_2$ modulo $4$ is trivial, so $a_2>0$.
By Corollary~\ref{cor:twoell}, $a_2\ge7$ and
$H_2'\supseteq B_2(a_2+2)$.

Suppose $\ell$ is odd. If $\Gamma_\ell'=\SL_2(\bz_\ell)$,
then $H_\ell=\Gamma_\ell$ and the inclusion is immediate.
Otherwise, by \cite[Theorems~4.1(i) and~4.2(i)]{Lombardo2015},
every element of $H_\ell$ has square determinant and the reduction
of $(\bz_\ell^\times H_\ell)\cap\SL_2(\bz_\ell)$ lies in a Cartan
or a Borel subgroup. Every element of $H_\ell$ is a scalar multiple
of an element of this intersection. Hence the residual span of $H_\ell$ is
contained in a two-dimensional algebra or a conjugate of the upper
triangular algebra. In particular $a_\ell\ge1$, so
\cite[Theorem~4.2(i)]{Lombardo2015} implies
$H_\ell'\supseteq B_\ell(4a_\ell)$.

Finally, $H_\ell'\subseteq\Gamma_\ell'$ and
$\ell^{n-v}\nmid b_0(K_\ell,A^2)$ implies $a_\ell\le n-v-1$.
Thus $4a_\ell\le4n-4$ at odd primes and $9\le a_2+2\le n$ at $2$.
\end{proof}

\begin{corollary}\label{cor:elllocalindex}
In the notation of Theorem~\ref{thm:elllocal}, the index
$j_\ell=[B_\ell(1):H_\ell'\cap B_\ell(1)]$ satisfies
\[
 j_\ell\mid\ell^{\max\{0,12a_\ell-3\}}\quad(\ell\text{ odd}),
 \qquad j_2\mid 2^{3a_2+3}.
\]
\end{corollary}
\begin{proof}
If $a_\ell=0$, then $j_\ell=1$. Otherwise take $r=4a_\ell$
for odd $\ell$ and $r=a_2+2$ at $2$. By \eqref{eq:elllocal}
and \eqref{eq:count},
$j_\ell\mid[B_\ell(1):B_\ell(r)]=\ell^{3(r-1)}$.
\end{proof}

For comparison, let $\delta_\ell=v_\ell(D(\ell))\ge a_\ell$.
Lombardo's bounds \cite[Corollary~7.6]{Lombardo2015} are
\[
 j_\ell\mid\ell^{48\delta_\ell+33}\quad(\ell\text{ odd}),
 \qquad j_2\mid 2^{144\delta_2+255}.
\]
At odd primes the improvement comes from estimating $\calL(H_\ell)$
by the additive index. At $2$ the bound follows from
Proposition~\ref{prop:twoindex} with $g=1$.

\subsection{From local indices to the adelic index}
To account for the choice of $K_\ell$ at odd primes, let
\begin{equation}\label{eq:mell}
 m_2=i_2(K_2),\qquad
 m_\ell=\max_{[L:K]\le24}i_\ell(L)\quad(\ell\text{ odd}),\qquad
 M_{\mathrm{odd}}=\prod_{\ell\ne2}m_\ell .
\end{equation}
By Proposition~\ref{prop:algebra}, the indices in each maximum are
powers of $\ell$ bounded by $b(24d,2,2h)$. Thus the maximum exists
and only finitely many factors differ from one.

\begin{proposition}\label{prop:ellindex}
With the notation of \eqref{eq:mell}, we have
\begin{equation}\label{eq:ellindex}
 I(A/K)\le2^6[K\cap\bq(\mu_\Lambda):\bq]\,m_2^3 M_{\mathrm{odd}}^{12}.
\end{equation}
\end{proposition}
\begin{proof}
Let $J$ consist of $2$ and the odd primes with $m_\ell>1$.
For $\ell=3,5$, the stabilizer of a line in $A[\ell]$ has index
at most $\ell+1\le24$ in $G_K$. Over its fixed field the residual
span is proper, so $3,5\in J$.

Since $v_2(m_2)=a_2$ and $v_\ell(m_\ell)\ge a_\ell$ for odd $\ell$,
Theorem~\ref{thm:elllocal} and \eqref{eq:cycloproj} imply
\[
 \pr_\ell U_\Lambda\supseteq\Gamma_\ell'\supseteq
 \begin{cases}
 B_\ell(4v_\ell(m_\ell)) & \text{if $\ell$ is odd},\\
 B_2(v_2(m_2)+2) & \text{if $\ell=2$}.
 \end{cases}
\]
In particular $\pr_\ell U_\Lambda=\SL_2(\bz_\ell)$ for $\ell\notin J$.
Applying Propositions~\ref{prop:separate} and~\ref{prop:finite},
we obtain
\[
 [G(\Lambda):U_\Lambda]
 \le Q_2(v_2(m_2)+2)
       \prod_{\ell\in J\setminus\{2\}}Q_\ell(4v_\ell(m_\ell))
 \le 2^6m_2^3M_{\mathrm{odd}}^{12}.
\]
Now apply \eqref{eq:detindex}.
\end{proof}

For an abelian variety $B/K$, let
$b_0(K,B;r)=\mathop{\mathrm{lcm}}_{[L:K]\le r} b_0(L,B_L)$.
A common multiple of all positive integers up to the uniform isogeny
bound works over each such $L$, so the least common multiple is
finite. By \eqref{eq:localdiv}, $m_2\mid b_0(K_2,A^2)$ and
$M_{\mathrm{odd}}\mid b_0(K,A^2;24)$, the odd factors being pairwise
coprime. Thus
\begin{equation}\label{eq:bzero}
 I(A/K)\le2^6d\,b_0(K_2,A^2)^3 b_0(K,A^2;24)^{12}.
\end{equation}
With $D(\infty)=b_0(K,A;24)^5 b_0(K,A^2;24)$, the right hand side
is at most $2^6d\,D(2)^3D(\infty)^{12}$.
The corresponding exponents in \cite[Theorem~9.1]{Lombardo2015}
are $144$ and $48$. No separate radical factor is needed here,
since every odd prime with $\Gamma_\ell'\ne\SL_2(\bz_\ell)$
already divides $M_{\mathrm{odd}}$.

\subsection{The adelic index in terms of degree and height}\label{subsec:height}
To estimate $M_{\mathrm{odd}}$ in \eqref{eq:ellindex}, we apply
Proposition~\ref{prop:algebra} to several primes over a single
field. We shall use the following variant of the argument in
\cite[Lemma~2.5 and Proposition~2.6]{Lombardo2015}.

\begin{lemma}\label{lem:product}
Let $u_1,\ldots,u_N$ be distinct integers greater than one.
Suppose that the product of any $t$ of them is at most $XY^t$
for $1\le t\le N$, where $X\ge1$ and $Y>1$. Then
$\prod_{i=1}^N u_i\le T^T X^5$ for $T=Y^{5/4}$.
\end{lemma}
\begin{proof}
The factors up to $T$ have product at most $T^T$ by distinctness.
If $k>0$ factors remain, their product lies in
$(Y^{5k/4},XY^k]$. Thus $Y^k<X^4$ and their product is at most $X^5$.
\end{proof}

For distinct odd primes $\ell_1,\ldots,\ell_t$, choose extensions
$L_j/K$ attaining the maxima in \eqref{eq:mell}. Their compositum
$L$ has $[L:K]\le24^t$. By Remark~\ref{rem:monotone} and
Proposition~\ref{prop:algebra} applied over $L$,
\begin{equation}\label{eq:jointbound}
 \prod_{j=1}^t m_{\ell_j}
 \le\prod_{j=1}^t i_{\ell_j}(L)
 \le b(24^td,2,2h).
\end{equation}
The key point is that the entire product of the $i_{\ell_j}(L)$
divides the degree of a single $L$-isogeny to $A_L^2$.

\begin{corollary}\label{cor:ellheight}
Let $A/K$ be an elliptic curve with $\End_{\overline K}(A)=\bz$.
For $d=[K:\bq]$ and $H_A=\max\{1,h_F(A),\log d\}$ we have
\begin{equation}\label{eq:ellheight}
 [\GL_2(\Zhat):\rho_{A,\Lambda}(G_K)]
   <\exp(10^{14400})\,(dH_A^2)^{516097}.
\end{equation}
\end{corollary}
\begin{proof}
For $A^2$ the exponent in \eqref{eq:b} is $2^{10}\cdot2^3=8192$.
Let
\[
 X_1=(200^2\cdot28^{256}dH_A^2)^{8192},\qquad
 Y_1=25^{8192},\qquad T_1=Y_1^{5/4}=5^{20480}.
\]
By Bernoulli's inequality, for $t\ge1$ we have
\[
 \max\{2h,\log(24^td),1\}\le(2+4t)H_A\le200(51/50)^tH_A.
\]
Since $24(51/50)^2<25$, the right hand side of \eqref{eq:jointbound}
is at most $X_1Y_1^t$. The nontrivial $m_\ell$ are powers of
distinct primes. Lemma~\ref{lem:product} therefore implies
$M_{\mathrm{odd}}\le T_1^{T_1}X_1^5$.

At $2$, we have $[K_2:K]\le192$ by Remark~\ref{rem:smaller} and
$\max\{2h,\log(192d),1\}\le7H_A$. Since $192\cdot7^2<200^2$,
$m_2\le b(192d,2,2h)\le X_1$. Substitution in \eqref{eq:ellindex}
yields
\begin{equation}\label{eq:before-rounding}
 I(A/K)\le 2^6d\,X_1^3(T_1^{T_1}X_1^5)^{12}
          =2^6d\,T_1^{12T_1}X_1^{63}.
\end{equation}
Thus the exponent of $dH_A^2$ is at most
$1+8192(3+12\cdot5)=516097$, since $H_A\ge1$.
For the constant, $5^{10}<10^7$ implies $T_1<10^{14336}$ and
$\log T_1<4\cdot10^4$. Hence
\[
 6\log2+12T_1\log T_1+63\cdot8192\log(200^2\cdot28^{256})
 <10^{14400}.\qedhere
\]
\end{proof}

In the exponent $1+8192(3+12\cdot5)$, the powers $3$ and $12$
come from the local indices in \eqref{eq:ellindex}, and the factor
$5$ comes from Lemma~\ref{lem:product}. The large constant in
\eqref{eq:ellheight} comes chiefly from $T_1^{12T_1}$.
Indeed, the bound $[L:K]\le24^t$ contributes $24^{8192t}$ to
\eqref{eq:jointbound}. Absorbing the logarithmic term increases
this to $25^{8192t}$. Thus the cutoff in Lemma~\ref{lem:product}
is already $T_1=5^{20480}$, and we bound the product of all
$m_\ell\le T_1$ at odd primes by $T_1^{T_1}$.

\begin{remark}\label{rem:extra}
Lombardo \cite[Remark~9.4]{Lombardo2015} also considers a stronger
isogeny estimate for powers of elliptic curves
\cite[Remark~2.3]{Lombardo2015}. We need only the case of $A^2$.
Suppose that for every finite extension $L/K$ each abelian surface
$L$-isogenous to $A_L^2$
admits an $L$-isogeny to $A_L^2$ of degree at most
\begin{equation}\label{eq:extra}
 10^{26}[L:\bq]^4\max\{1,h_F(A),\log[L:\bq]\}^4.
\end{equation}
Lombardo's bound in this case is
$\exp(1.9\cdot10^{10})(dH_A)^{12395}$. Under \eqref{eq:extra}
we obtain
\[
 I(A/K)<\exp(2\cdot10^9)(dH_A)^{253}.
\]

Indeed, let $X_*=10^{26}(2000dH_A)^4$ and $T_*=25^5$.
Apply \eqref{eq:extra} to the surface in Proposition~\ref{prop:algebra}
over the same compositum $L$ as in \eqref{eq:jointbound}.
Since $24(51/50)<25$, the product of the $t$ factors is at most
$X_*(25^4)^t$. Also $m_2\le X_*$ since $192\cdot7<2000$.
Thus \eqref{eq:before-rounding} holds with $X_*,T_*$ in place of
$X_1,T_1$. Now $1+4\cdot63=253$ and $T_*=9765625$, so
\[
 6\log2+12T_*\log T_*+63\log(10^{26}\cdot2000^4)<2\cdot10^9.
\]
\end{remark}
\fi
\section*{Declarations}

\subsection*{Conflict of Interest}
The author declares no conflict of interest.


\subsection*{Data Availability}
No data were used in this study.


\begin{thebibliography}{99}

\bibitem{ChenChengCui}
J. Chen, C. Cheng and Y. Cui,
\emph{The independence of Galois representations from abelian varieties of $\mathrm{GL}_2$-type}, \href{http://maths.nju.edu.cn/~ccheng/Research/GL2type.pdf} {to appear in J. Number Theory}.

\ifellipticcomparison
\bibitem{Furio}
L. Furio,
\emph{Effective bounds for adelic Galois representations attached to
elliptic curves over the rationals}, arXiv:2412.10340v5.
\fi

\bibitem{GaudronRemond}
\'E. Gaudron and G. R\'emond,
\emph{Polarisations et isog\'enies},
Duke Math. J. \textbf{163} (2014), no.~11, 2057--2108.

\bibitem{Giudici}
M. Giudici,
\emph{Maximal subgroups of almost simple groups with socle $\PSL(2,q)$},
arXiv:math/0703685.

\bibitem{Lombardo2015}
D. Lombardo,
\emph{Bounds for Serre's open image theorem for elliptic curves over number fields},
Algebra Number Theory \textbf{9} (2015), no.~10, 2347--2395.

\bibitem{Lombardo2016}
D. Lombardo,
\emph{Explicit surjectivity of Galois representations for abelian surfaces
and $\mathrm{GL}_2$-varieties},
J. Algebra \textbf{460} (2016), 26--59.

\bibitem{LombardoProducts}
D. Lombardo,
\emph{An explicit open image theorem for products of elliptic curves},
J. Number Theory \textbf{168} (2016), 386--412.

\bibitem{MasserWustholz}
D. Masser and G. W\"ustholz,
\emph{Isogeny estimates for abelian varieties, and finiteness theorems},
Ann. of Math. (2) \textbf{137} (1993), 459--472.

\bibitem{Pink1993}
R. Pink,
\emph{Classification of pro-$p$ subgroups of $\SL_2$ over a $p$-adic
ring, where $p$ is an odd prime},
Compositio Math. \textbf{88} (1993), 251--264.

\bibitem{Ribet}
K. A. Ribet,
\emph{Galois action on division points of Abelian varieties with real
multiplications}, Amer. J. Math. \textbf{98} (1976), 751--804.

\bibitem{Serre1968}
J.-P. Serre,
\emph{Abelian $\ell$-adic representations and elliptic curves},
W. A. Benjamin, New York--Amsterdam, 1968.

\bibitem{Serre1972}
J.-P. Serre,
\emph{Propri\'et\'es galoisiennes des points d'ordre fini des courbes
elliptiques}, Invent. Math. \textbf{15} (1972), 259--331.

\bibitem{Serre2013}
J.-P. Serre,
\emph{Un crit\`ere d'ind\'ependance pour une famille de repr\'esentations
$\ell$-adiques}, Comment. Math. Helv. \textbf{88} (2013), no.~3,
541--554.

\end{thebibliography}
\end{document}